\documentclass[11pt,a4paper]{article}
\usepackage[T1]{fontenc}
\usepackage{lmodern,amsmath,amssymb,amsthm,microtype}
\usepackage[margin=23mm]{geometry}
\usepackage{tikz,placeins}
\definecolor{figInk}{HTML}{293C48}
\definecolor{figBlue}{HTML}{286D82}
\definecolor{figRed}{HTML}{983B32}
\definecolor{figGrid}{HTML}{D7E0E3}
\usepackage{hyperref}
\newtheorem{theorem}{Theorem}
\newtheorem{lemma}[theorem]{Lemma}
\newtheorem{proposition}[theorem]{Proposition}
\newcommand{\K}{\mathcal K}
\newcommand{\Hh}{\mathcal H}
\newcommand{\C}{\mathcal C}
\newcommand{\norm}[1]{\lVert #1\rVert}
\newcommand{\co}{\overline{\operatorname{conv}}}
\newcommand{\HH}{\mathbb H}
\newcommand{\R}{\mathbb R}
\newcommand{\ind}{\mathbf 1}
\newcommand{\ip}[2]{\langle #1,#2\rangle}
\newcommand{\dist}{\operatorname{dist}}
\newcommand{\dd}{\,\mathrm d}

\hypersetup{pdftitle={On the chromatic number of the hyperbolic plane}}

\author{Vsevolod Voronov\footnote{Caucasus Mathematical Center of Adyghe State University, Moscow Institute of Physics and Technology \\email:  v-vor@yandex.ru}}
\title{On the chromatic number of the hyperbolic plane}

\begin{document}

\maketitle

\begin{abstract}
For every forbidden distance $d>0$, the ordinary and measurable chromatic
numbers of the hyperbolic plane coincide. Their common
value lies between $(\log 2/8-o(1))d/(\log d)^2$ and $(1+o(1))d/\log d$
as $d\to\infty$. 
\end{abstract}

\section{Introduction}

For $d>0$, let $\chi(\HH^2;d)$ be the least number of colors needed to
color the hyperbolic plane of curvature $-1$ so that points at distance
$d$ have different colors. We call such a coloring \emph{proper}.
For $\chi_m(\HH^2;d)$ we also require the color classes to be measurable
with respect to completed hyperbolic area.

Exoo and Ismailescu~\cite{EI} proved that $\chi(\HH^2;d)\ge5$ for a
distance $d\approx1.37503$. DeCorte and Golubev~\cite{DG} proved that
$\chi_m(\HH^2;d)\ge6$ for all sufficiently large $d$.
In a related spacetime problem, Davies~\cite{DaviesSpacetime} proved that
every finite coloring of $\mathbb Q^2$ contains two points $(x,y)$ and
$(x',y')$ of the same color with $(x-x')^2-(y-y')^2=1$.

The classical seven-coloring of the Euclidean unit-distance graph
uses regular hexagons and is usually attributed to
J.~Isbell~\cite[Chs.~2--3]{Soifer}.
Sz\'ekely~\cite{Szekely} gave another seven-coloring using staggered
rows of squares with unit diagonals.
Kloeckner~\cite[\S2.2 and Theorem~2.1]{Kloeckner} adapted Sz\'ekely's
method to the hyperbolic plane and obtained an upper bound linear in $d$
for large $d$.
Parlier and Petit~\cite{PP} improved this bound using horocyclic tilings.

\begin{theorem}\label{th:plane}
For every $d>0$,
\[
  \chi(\HH^2;d)=\chi_m(\HH^2;d).
\]
As $d\to\infty$,
\[
 \left(\frac{\log 2}{8}-o(1)\right)\frac d{(\log d)^2}
 \ \le\ \chi(\HH^2;d)\ \le\
 \frac d{\log d}+
 \bigl(2\log\log d+1+o(1)\bigr)\frac d{(\log d)^2}.
\]
\end{theorem}

In particular, $\chi(\HH^2;d)=d^{1+o(1)}$ as $d\to\infty$.
This rules out a uniform upper bound, answering Kahle's question~\cite[Question~2]{Kahle}, and
confirms the suggestion of Exoo and Ismailescu~\cite[\S6]{EI} that
larger distances may yield stronger lower bounds.

We prove the lower and upper bounds for measurable colorings in
Sections~\ref{sec:lower} and~\ref{sec:upper}. Section~\ref{sec:transfer}
proves the equality for every $d>0$.

\paragraph{AI use statement}
The author made extensive use of GPT 6.x Astra in obtaining all results in this article.
The author takes full responsibility for the results, their proofs, and any errors.

\section{The measurable lower bound}\label{sec:lower}
\paragraph{A finite tree.}
Let $T$ be the complete binary tree of depth $n=4s$. Let $G$ be the graph
whose vertices are those of $T$ at the $s$ even depths in $(n/2,n]$,
with an edge between $v$ and $w$ if their depths differ and
$\dist_T(v,w)=n$. For distinct retained depths $i,j$, two vertices
at these depths are adjacent in $G$ precisely when their last common ancestor
in $T$ has depth $k=(i+j-n)/2$. Fix a vertex at depth $i$. Its $G$-neighbors at depth
$j$ are exactly the $2^{j-k-1}$ descendants at that depth of the opposite
child of its depth-$k$ ancestor.
Thus all vertices at each fixed retained depth have the same degree in $G$.

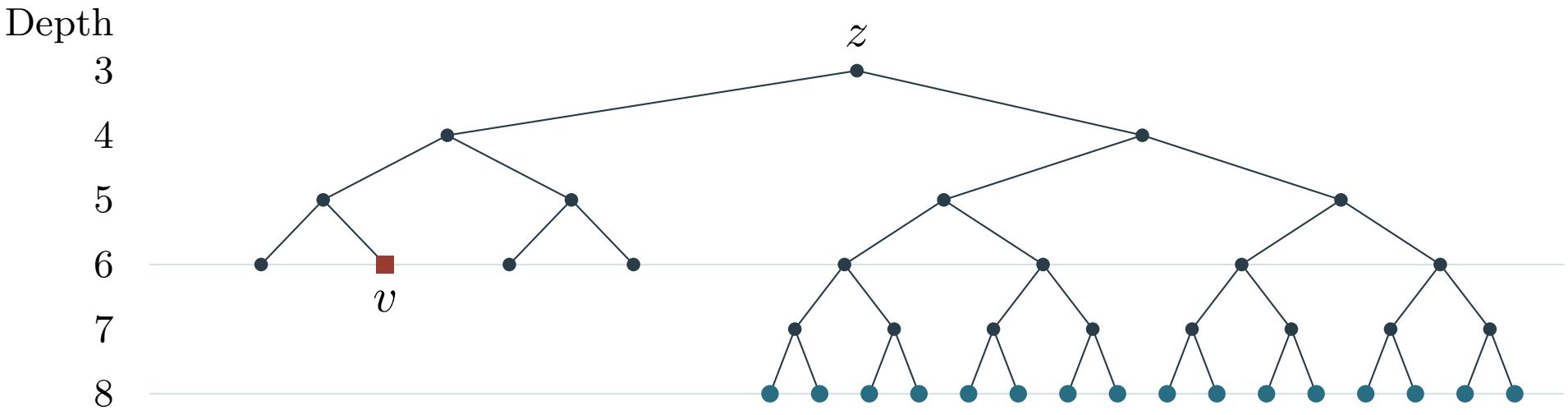
\begin{figure}[!ht]
\centering
\begin{tikzpicture}[x=1cm,y=-.52cm,
    branch/.style={draw=figInk,thin},
    vertex/.style={circle,fill=figInk,inner sep=1.1pt}]
  \node[anchor=east,font=\footnotesize] at (-.35,-.7) {Depth};
  \foreach \row/\depth in {0/3,1/4,2/5,3/6,4/7,5/8}{
    \node[anchor=east,font=\footnotesize] at (-.35,\row) {$\depth$};}
  \foreach \row in {3,5}{\draw[figGrid] (-.2,\row)--(11.2,\row);}
  \coordinate (ancestor) at (5.5,0);
  % The left child is expanded through depth 6 and the right through depth 8.
  \foreach \side/\centerx/\width/\levels in {L/2.2/4/2,R/7.8/6.4/4}{
    \foreach \level in {0,...,\levels}{
      \pgfmathtruncatemacro{\countlast}{2^\level-1}
      \foreach \idx in {0,...,\countlast}{
        \coordinate (\side-\level-\idx) at
          ({\centerx+\width*((\idx+.5)/2^\level-.5)}, {1+\level});
        \ifnum\level=0
          \draw[branch] (ancestor)--(\side-\level-\idx);
        \else
          \pgfmathtruncatemacro{\parentlevel}{\level-1}
          \pgfmathtruncatemacro{\parentidx}{floor(\idx/2)}
          \draw[branch] (\side-\parentlevel-\parentidx)--(\side-\level-\idx);
        \fi
        \node[vertex] at (\side-\level-\idx) {};
      }
    }
  }
  \node[vertex,label=above:{$z$}] at (ancestor) {};
  \node[rectangle,fill=figRed,inner sep=2pt,label=below:{$v$}] at (L-2-1) {};
  \foreach \idx in {0,...,15}{\fill[figBlue] (R-4-\idx) circle (2pt);}
\end{tikzpicture}
\caption{The vertex $v$ (red square) and its $G$-neighbors (blue dots).}
\label{fig:abstract-tree}
\end{figure}

In Figure~\ref{fig:abstract-tree}, $n=8$ and the retained depths are $6$
and $8$. The path from $v$ to each of the sixteen vertices shown at
depth $8$ passes through $z$ and has length $(6-3)+(8-3)=8$.

Define the probability measure $\mu$ on $V(G)$ by giving each retained
depth equal mass and dividing it uniformly among the vertices at that depth.

Fix an independent set $I$ in $G$. For each vertex $z$ of $T$ at depth
$k\le n/2$, let $A_z$ be the set of depths of descendants of $z$ that
belong to $I$. Let $H_z$ be the graph on $A_z$ joining distinct $i,j$
when $i+j<n+2k$. The \emph{energy} of $I$ at $z$ is
\[
  E(z)=\sum_{i\in A_z}2^{\deg_{H_z}(i)}.
\]

\begin{proposition}\label{prop:tree-mass}
Every independent set in $G$ has $\mu$-mass at most $\alpha=(1+\log_2 n)/s$.
\end{proposition}
\begin{proof}
We use the energy argument of
Bousquet et al.~\cite[proof of Theorem 2.5]{BEHJ}.
Let $T_k$ be the set of $2^k$ vertices of $T$ at depth $k$. For the fixed set $I$,
the mean energy at depth $k$ is the uniform average
\[
  \overline E_k=2^{-k}\sum_{z\in T_k}E(z).
\]
Since the retained depths are even, moving from a vertex $z$ at depth
$k<n/2$ to a child can add only the matching $i+j=n+2k$ to the graph
on occupied depths.
If both matched depths are occupied below $z$, all their occupied
vertices lie in the same child's subtree, by independence. Their energy terms
therefore at most double in that child and vanish in the other.
Unmatched terms cannot increase in either child. Hence the two children
$z_0,z_1$ satisfy 
\[
(E(z_0)+E(z_1))/2\le E(z).
\]
Averaging over $z\in T_k$ gives $\overline E_{k+1}\le\overline E_k$.
At the root, $i+j>n$ for all retained depths, so $H_z$ has no edges and
\[
\overline E_0\le s.
\]
For $z$ uniform in $T_{n/2}$, put $a=|A_z|$. At this depth $H_z$ is
complete, so $E(z)=a2^{a-1}$. The function $\varphi(x)=x2^{x-1}$ is
increasing and convex on $[0,\infty)$. Jensen's inequality gives
\[
 \varphi(\mathbb E a)\le\mathbb E\varphi(a)=\overline E_{n/2}\le s.
\]
Since $\varphi(1+\log_2 s)=s(1+\log_2 s)\ge s$, we obtain
\[
 \mathbb E a\le1+\log_2 s\le1+\log_2 n.
\]
Under $\mu$, the depth-$n/2$ ancestor is uniform in $T_{n/2}$
independently of the chosen depth.
Membership in $I$ requires that depth to lie in $A_z$, so
\[
\mu(I)\le\mathbb E a/s.
\]
\end{proof}

\begin{proposition}\label{prop:tree-labeling}
Let $\alpha=(1+\log_2 n)/s$. If a random $q$-labeling of $G$ makes each edge
monochromatic with probability at most $p$, then for every $0<\tau<1$,
\[
  1-q\tau-sp/\tau\le q\alpha .
\]
\end{proposition}
\begin{proof}
Fix a labeling and write $P_i^c(z)$ for the
fraction of depth-$i$ descendants of $z$ with label $c$. Delete a
vertex of depth $i$ and label $c$ if some ancestor $z$ of depth at most
$n/2$ has $P_i^c(z)<\tau$. The first such ancestors have disjoint
subtrees, so the deleted mass is at most $q\tau$.

Next fix $i<j$ and a vertex at the splitting depth $(i+j-n)/2$. For each ordering
$(A,B)$ of its children, delete the depth-$i$ vertices of label $c$
under $A$ if $P_j^c(B)\ge\tau$. Use the original densities throughout.
Write $x=P_i^c(A)$ and $y=P_j^c(B)$. For label $c$, the fraction of
depth-$i$ vertices under $A$ selected by this rule is bounded by
\[
  x\,\ind_{\{y\ge\tau\}}\le \frac{xy}{\tau}.
\]
Summing the products over labels and averaging over the split, its orientation
and the labeling gives the collision probability of two uniform opposite
descendants, which is at most $p$. The expected mass
deleted for this level pair is at most $p/(s\tau)$. No monochromatic
edge survives, since its depth-$j$ endpoint passed the first test at $B$.
Summing over the $\binom s2$ level pairs gives
\[
  \mathbb E[\text{surviving mass}]
  \ge 1-q\tau-\binom s2\frac{p}{s\tau}
  \ge 1-q\tau-\frac{sp}{\tau}.
\]
Each surviving label class is independent,
so Proposition~\ref{prop:tree-mass} bounds their total mass by $q\alpha$.
\end{proof}

\paragraph{Comparing nearby curves.}
To apply Proposition~\ref{prop:tree-labeling}, we will place $T$ at random
in $\HH^2$ and label its vertices by a proper measurable coloring.
The length of an edge of $G$ may differ slightly from $d$, and even a
small displacement can change a point's color. With one endpoint moved
to $(0,1)$, the other traces a curve close to the circle of radius $d$.
Lemma~\ref{le:curves} compares averages along this curve and the
corresponding circular arc to bound the probability of equal colors.

Identify the upper half-plane with the affine group
$\mathcal G=\R\rtimes\R_{>0}$ under the product
$(x,y)(x',y')=(x+yx',yy')$. Left multiplication is an isometry.
Right translations $U_h f(g)=f(gh)$ are unitary for right Haar measure
$\dd\rho=\dd x\dd y/y$~\cite[\S0]{GQS}. This measure and hyperbolic
area $\dd x\dd y/y^2$ have the same null sets. Put $S=\sqrt{2\cosh d}$. For a fixed sign
$\omega=\pm1$ and a real profile $f$ on $[a,a+1]$, set
\[
 h_f(u)=(\omega S e^{u/2}f(u),e^u),\qquad
 T_f=\int_a^{a+1} U_{h_f(u)}\dd u .
\]
For $|u|\le d$ the exact-distance profile is $b_d(u)=\sqrt{1-\cosh u/\cosh d}$:
the half-plane distance formula gives $\dist((0,1),h_{b_d}(u))=d$.

\begin{lemma}\label{le:curves}
If $f,g$ are within $\delta\le1/4$ of $1$ in $C^1[a,a+1]$, then for
some absolute constant $C$,
\[
  \|T_f-T_g\|\le C\sqrt{\delta\log(2/\delta)}.
\]
\end{lemma}
\begin{proof}
Let $\nu_{f,g}$ be the law of $h_f(u)^{-1}h_g(v)$ for independent
uniform $u,v\in[a,a+1]$. Since $U_h^*=U_{h^{-1}}$, we have
$T_f^*T_g=\int U_h\,d\nu_{f,g}(h)$. Put $\sigma=\nu_{f,g}-\nu_{1,1}$.
For every unit vector $F\in L^2(\rho)$, unitarity gives
\[
 \|(T_f^*T_g-T_1^*T_1)F\|_2
 \le \int \|U_hF\|_2\,d|\sigma|(h)=\|\sigma\|_{\rm TV}.
\]
Thus the total variation of $\sigma$ bounds the operator norm.

Write $u=a+r$, $v=u+w$, so $\dd u\dd v=\dd r\dd w$.
The log height of the increment is $w$. Up to the fixed factor
$\omega S e^{-a/2}$, its horizontal coordinate is
\[
 X(r)=e^{-r/2}\{e^{w/2}g(a+r+w)-f(a+r)\},\qquad
 r\in[0,1]\cap[-w,1-w].
\]
For $f=g=1$ this is $X_0(r)=e^{-r/2}(e^{w/2}-1)$. Since
$X_0'=-X_0/2$ and $f,g$ are within $\delta$ of $1$ in $C^1$, there
are absolute constants $c,C_1>0$ such that for $|w|\le1$,
\[
  c|w|\le |X_0'|\le C_1|w|,\qquad |X_0''|\le C_1|w|,\qquad
  \|X-X_0\|_{C^1}\le C_1\delta.
\]
Take $C_0=2C_1/c$. If $|w|>C_0\delta$, then
$|X'-X_0'|\le C_1\delta<c|w|/2$. Thus both maps are strictly monotone
and both derivatives have magnitude at least $c|w|/2$.

For such $w$, the images of $\dd r$ under $X$ and $X_0$ have densities
$1/|X'|$ and $1/|X_0'|$ evaluated at the respective inverses.
The corresponding endpoints differ by $O(\delta)$, so the mass outside
the overlap is $O(\delta/|w|)$. On the overlap the mean value theorem
bounds the difference of the inverses by $O(\delta/|w|)$. Since
$|X_0''|\le C_1|w|$, the derivatives at these inverse points differ
by $O(\delta)$ and the densities by $O(\delta/|w|^2)$. The overlap has
length $O(|w|)$, so its contribution is also $O(\delta/|w|)$.

For $|w|\le C_0\delta$ each image measure has mass at most one, so
their difference has total variation at most two. Integrating in $w$ gives
\[
 \|\sigma\|_{\rm TV}\ll \delta+
 \int_{C_0\delta<|w|\le1}\frac{\delta}{|w|}\,\dd w
 \ll\delta\log(2/\delta).
\]
In the expansion of $(T_f-T_g)^*(T_f-T_g)$, subtract $T_1^*T_1$ from
each of the four products. These terms cancel, so the triangle inequality
gives $\|T_f-T_g\|^2\ll\delta\log(2/\delta)$.
\end{proof}

\begin{figure}[!htbp]
\centering
\begin{tikzpicture}[x=1cm,y=1cm, font=\footnotesize,
    guide/.style={draw=figGrid,thin}, axis/.style={draw=figInk,thin},
    branch/.style={draw=figBlue,line width=.75pt},
    inkdot/.style={circle,fill=figBlue,inner sep=1.4pt}]
\node[anchor=west,font=\sffamily\small\bfseries,text=figInk]
  at (0,4.72) {(a) Three levels of the placement};
% X=x/(S Q^{-n/2}), Q=5/2. The vertical coordinate is ordinary height.
\begin{scope}[shift={(1.04,.53)},x=3.44cm,y=3.41cm]
  \foreach \v/\lab in {1/1,.4/{Q^{-1}},.16/{Q^{-2}},.064/{Q^{-3}}}{
    \draw[guide] (0,\v)--(1.64,\v);
    \node[anchor=east,font=\scriptsize] at (-.035,\v) {$\lab$};}
  \draw[axis,->] (-.025,0)--(1.73,0) node[right] {$X$};
  \node[anchor=south east] at (-.04,1.04) {$y$};
  \foreach \v in {0,1}{
    \draw[axis] (\v,0)--(\v,-.018);
    \node[below,font=\scriptsize] at (\v,-.018) {$\v$};}
  \foreach \d in {0,1,2}{
    \pgfmathtruncatemacro{\lastv}{2^\d-1}
    \foreach \j in {0,...,\lastv}{
      \pgfmathsetmacro{\xv}{
        (\d>0)*mod(floor(\j/2^max(0,\d-1)),2)
        +.4*(\d>1)*mod(\j,2)}
      \pgfmathsetmacro{\yv}{.4^\d}
      \draw[branch] (\xv,\yv)--(\xv,{.4*\yv});
      \draw[branch] (\xv,\yv)--({\xv+\yv},{.4*\yv});}}
  \foreach \a in {0,1}{
    \node[inkdot] at (\a,.4) {};
    \foreach \b in {0,1}{
      \node[inkdot] at ({\a+.4*\b},.16) {};
      \foreach \c in {0,1}{\node[inkdot] at ({\a+.4*\b+.16*\c},.064) {};}}}
  \node[inkdot] at (0,1) {};
  \node[above right,inner sep=2pt] at (0,1) {$\varnothing$};
  \node[above right,inner sep=2pt] at (0,.4) {$\mathtt{0}$};
  \node[above right,inner sep=2pt] at (1,.4) {$\mathtt{1}$};
\end{scope}
\begin{scope}[shift={(7.9,0)}]
\node[anchor=west,font=\sffamily\small\bfseries,text=figInk]
  at (0,4.72) {(b) A pair at tree distance eight};
\node[anchor=east,font=\sffamily\scriptsize,text=figInk] at (.69,4.18) {Depth};
\foreach \j in {3,...,8}{
  \pgfmathsetmacro{\yv}{3.89-.62*(\j-3)}
  \draw[guide] (.73,\yv)--(5.4,\yv);
  \node[anchor=east,font=\scriptsize] at (.67,\yv) {$\j$};}
\coordinate (zz) at (2.15,3.89);
\coordinate (vv) at (2.15,2.03);
\coordinate (ww) at (5.25,.79);
\draw[branch] (zz)--(vv);
\draw[branch] (zz)--(5.25,3.27)--(ww);
\foreach \j in {4,5}{\node[inkdot] at (2.15,{3.89-.62*(\j-3)}) {};}
\foreach \j in {4,...,7}{\node[inkdot] at (5.25,{3.89-.62*(\j-3)}) {};}
\node[inkdot] at (zz) {};
\node[above right,inner sep=2pt] at (zz) {$z=\mathtt{010}$};
\draw[figRed,line width=1pt,dash pattern=on 3pt off 2pt] (vv)--(ww)
  node[midway,above,sloped,font=\sffamily\scriptsize,fill=white,
       text=figRed,inner sep=1.2pt]{edge of $G$};
\fill[figRed] (vv) circle (2.05pt);
\fill[figRed] (ww) circle (2.05pt);
\node[anchor=east,inner sep=3pt] at (vv) {$z\mathtt{000}$};
\node[anchor=west,inner sep=3pt] at (ww) {$z\mathtt{10000}$};
\end{scope}
\end{tikzpicture}
\caption{The placement of $T$ and an edge of $G$.}
\label{fig:tree}
\end{figure}
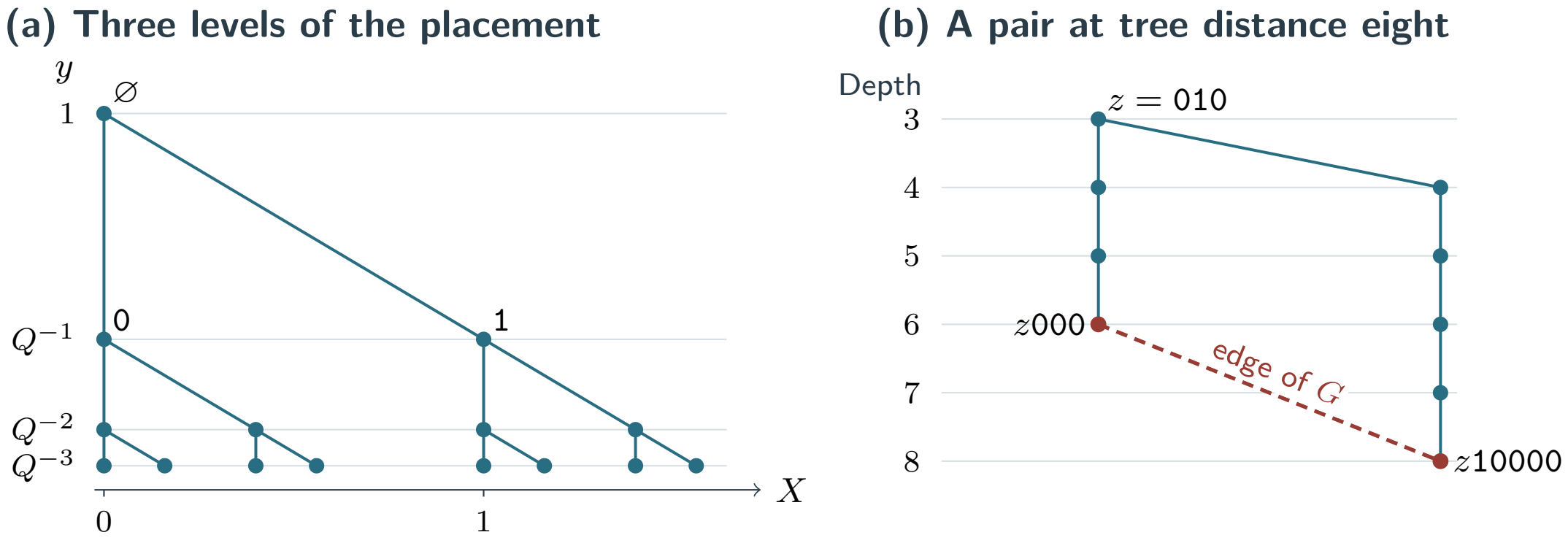

\paragraph{Placing the tree.}
Take the largest $n\in4\mathbb N$ such that $n(L+1)/2\le d$, where
$L=4\log(n\log n)$. Choose $t$ uniformly in $[0,1]$ and put $Q=e^{L+t}$.
Place the vertex with binary word $(\epsilon_1,\ldots,\epsilon_i)$ at
\[
 p_v=(x_v,y_v)=
 \left(S Q^{-n/2}\sum_{\ell=1}^i\epsilon_\ell Q^{1-\ell},\ Q^{-i}\right).
\]
In the coordinates $X=x/(S Q^{-n/2})$ and $y$, the children of $(X,y)$
are at $(X,y/Q)$ and $(X+y,y/Q)$. Figure~\ref{fig:tree}(a) uses $Q=5/2$
for clarity and shows $y$ on a linear scale.

In Figure~\ref{fig:tree}(b), the solid segments trace the two branches
on a logarithmic height scale. The dashed segment joins two vertices
at distance $8$ in $T$. Their hyperbolic distance need not equal $d$.

For an edge $vw$ of $G$ with endpoints at depths $i,j$, let $k$ be the common prefix length and
$M=i-j\ne0$. The identity $i+j-2k=n$ cancels the scale of the first
differing digit. Thus $p_v^{-1}p_w=h_f(u)$, where $u=M(L+t)$,
the sign is fixed, and padding the shorter word with zeros gives
\[
 f(u)=\frac{|x_w-x_v|}{S\sqrt{y_vy_w}}
     =1+\sum_{r\ge1} c_r e^{-ru/M},\qquad c_r\in\{-1,0,1\}.
\]
Hence $\|f-1\|_{C^1}\ll e^{-L}$. Also $|M|\le n/2-2$, so
$|u|\le d-2(L+1)$ and $\|b_d-1\|_{C^1}\ll e^{-2L}$ there.
The variable $u$ is uniform on an interval of integer length $|M|$.
Partition it into unit intervals and apply Lemma~\ref{le:curves} on
each. The two averaged operators differ in norm by
$O(\sqrt{L e^{-L}})=O(n^{-2}(\log n)^{-3/2})$.

To turn this into a probability, let $\kappa$ be a proper measurable
$q$-coloring and label $v$ by $\kappa(gp_v)$. Choose $g$ independently of $t$,
uniformly with respect to right Haar measure on
\[
  B_R=\{(x,e^z):|x|\le e^{3R},\ |z|\le R\}.
\]
For $h$ in a fixed compact set,
$|B_R h\mathbin{\triangle} B_R|=o(|B_R|)$ uniformly: the changes in
$z,x$ are $O(1),O(e^R)$, respectively. Put
$F_c=\ind_{B_R\cap\{\kappa=c\}}$. After changing variables $g\mapsto gp_v$,
the collision probability on the edge $vw$ of $G$ is
\[
  \Pr\bigl(\kappa(gp_v)=\kappa(gp_w)\bigr)
  =\frac{1}{|B_R|}\sum_c\ip{T_f F_c}{F_c}+o_R(1),
\]
where $T_f$ and $T_{b_d}$ now average over the whole $u$-interval.
Since $g$ and $gh_{b_d}(u)$ are at distance $d$, properness gives
$\ip{T_{b_d}F_c}{F_c}=0$ for each color $c$. Thus
\[
 \frac{1}{|B_R|}\sum_c\ip{T_f F_c}{F_c}
 \le \|T_f-T_{b_d}\|\,\frac{\sum_c\|F_c\|_2^2}{|B_R|}
 =\|T_f-T_{b_d}\|.
\]
Changing representatives on null sets does not affect these integrals,
by right invariance at each fixed $t$. The graph $G$ is finite,
so taking $R$ large gives a common collision bound
$p=O(n^{-2}(\log n)^{-3/2})$.
With $\tau=1/n$ the error term in Proposition~\ref{prop:tree-labeling}
is $sp/\tau=n^2p/4=o(1)$, so
\[
  q\ge (1-o(1))\frac{n}{4\log_2 n}.
\]
Since $n\sim d/(2\log d)$, this gives the lower bound in
Theorem~\ref{th:plane} for $\chi_m(\HH^2;d)$.

\FloatBarrier
\section{The upper bound}\label{sec:upper}
We improve the linear upper bound of Parlier and Petit~\cite{PP} by
carefully choosing the row height in Kloeckner's horocyclic tiling
method~\cite{Kloeckner}.
By the de Bruijn--Erd\H{o}s theorem applied to the tile graph defined
below, it suffices to color every finite patch of tiles with the same
finite palette. In the upper half-plane model, we may dilate each patch
so that its lowest row starts at height $1$.

Put $W=2\sinh(d/2)$ and choose an even $b\ge8$ with $b-1\le W^2$.
Partition the row $b^i\le y<b^{i+1}$ into half-open tiles of width
$Wb^i$ centered horizontally at $mWb^i$, $m\in\mathbb Z$. Each tile
avoids $d$. Indeed, dilate its bottom height to $1$. For $1\le y\le z<b$
in the tile one has
\[
  |x-x'|<W,\qquad (z-y)^2\le(b-1)(z-y)\le W^2(yz-1).
\]
Hence $(x-x')^2+(z-y)^2<W^2yz$, while a pair at distance $d$ satisfies equality.

Join distinct tiles containing a pair at distance at most $d$.
In a finite subgraph, repeatedly delete the leftmost tile in the lowest
occupied row. Color the tiles in reverse deletion order, giving each
the smallest available color.

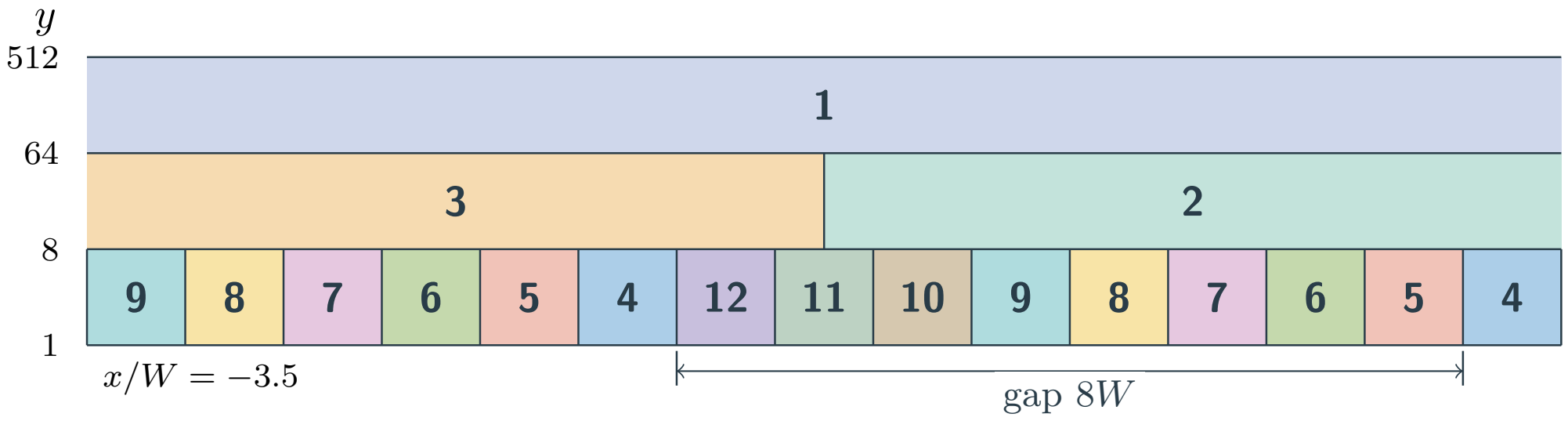
\begin{figure}[!htb]
\centering
\begin{tikzpicture}[x=.83cm,y=.81cm,font=\small,
   edge/.style={draw=figInk,line width=.47pt},
   tilenum/.style={font=\sffamily\bfseries\small,text=figInk}]
% Window [-3.5,11.5] in x/W. Only the top and middle tiles are cropped.
\definecolor{tile1}{HTML}{CFD7EB}  \definecolor{tile2}{HTML}{C3E3DB}
\definecolor{tile3}{HTML}{F6DBB1}  \definecolor{tile4}{HTML}{ACCEE8}
\definecolor{tile5}{HTML}{F1C3B8}  \definecolor{tile6}{HTML}{C5D9AD}
\definecolor{tile7}{HTML}{E6C8E0}  \definecolor{tile8}{HTML}{F8E4A7}
\definecolor{tile9}{HTML}{AFDCDE}  \definecolor{tile10}{HTML}{D6C8AF}
\definecolor{tile11}{HTML}{BDD2C3} \definecolor{tile12}{HTML}{C8BFDD}
\fill[tile1] (-3.5,2) rectangle (11.5,3);
\fill[tile3] (-3.5,1) rectangle (4,2);
\fill[tile2] (4,1) rectangle (11.5,2);
\foreach \m in {-3,...,11}{
   \pgfmathtruncatemacro{\col}{4+mod(11-\m,9)}
   \fill[tile\col] ({\m-.5},0) rectangle ({\m+.5},1);
   \node[tilenum] at (\m,.5) {\col};}
\foreach \m in {-3,...,12}{\draw[edge] ({\m-.5},0)--({\m-.5},1);}
\draw[edge] (4,1)--(4,2);
\foreach \j in {0,...,3}{\draw[edge] (-3.5,\j)--(11.5,\j);}
\foreach \j/\val in {0/1,1/8,2/64,3/512}{
   \node[anchor=east,font=\scriptsize] at (-3.62,\j) {$\val$};}
\node[anchor=east] at (-3.65,3.36) {$y$};
\node[tilenum] at (4,2.5) {1};
\node[tilenum] at (.25,1.5) {3}; \node[tilenum] at (7.75,1.5) {2};
\foreach \m in {2.5,10.5}{\draw[edge] (\m,-.06)--(\m,-.42);}
\draw[<->,figInk,thin] (2.5,-.27)--(10.5,-.27)
  node[midway,below,fill=white,inner sep=2pt,font=\footnotesize] {gap $8W$};
\node[anchor=west,font=\scriptsize] at (-3.5,-.34) {$x/W=-3.5$};
\end{tikzpicture}
\caption{A greedy coloring of the centered tiling, with height on a logarithmic scale.}
\label{fig:tiles}
\end{figure}

Figure~\ref{fig:tiles} shows a finite patch for $b=8$,
$d=\operatorname{arcosh}(9/2)$ and $W=\sqrt7$. The two upper rows
extend beyond the window. We color the top tile first, then each
successive row from right to left.

In the bottom row, two points at distance at most $d$ have horizontal
separation strictly less than $8W$. Thus we can reuse color $4$ nine
columns to the left, where the gap between the two tiles is $8W$.

Consider any tile at the moment of deletion.
With its bottom height normalized to $1$ and horizontal units set to $W$,
write $x_0$ for its center. It has at most $b$ neighbors to its right in
the same row. A neighbor $j$ rows higher must meet, in horizontal projection,
the interval of radius $R_j=1/2+b^{1+j/2}$ about $x_0$, since a forbidden
pair has horizontal separation at most $\sqrt{yz}$ in these units.
There are no neighbors above $J=\lceil d/\log b\rceil$.
The next two rows contribute $O(\sqrt b)$ and $O(1)$ candidates.
For $j\ge3$, $2R_j<b^j$, so there is only one candidate unless the
interval meets a grid boundary, and at most two even then.

Boundaries at levels $j<k$ are separated by at least $b^j/2$: in units
of $b^j$ the first are half-integers and the second integers. Thus two
exceptional levels satisfy
\[
  \frac{b^j}{2}\le R_j+R_k\le 3b^{1+k/2},
  \qquad\text{so}\qquad k\ge 2j-4.
\]
There are only $O(\log(2+J))$ such levels. Greedy
coloring of finite subgraphs, followed by compactness, gives at most
\[
 b+\frac d{\log b}+O\bigl(\sqrt b+\log(2+J)\bigr)
\]
colors. Each color class is a countable union of Borel tiles. Taking $b$ to
be the nearest even integer to $d/(\log d)^2$ and expanding $1/\log b$
gives the upper bound in Theorem~\ref{th:plane}.

\FloatBarrier
\section{Transfer to measurable colorings}\label{sec:transfer}

\begin{theorem}[Transfer]\label{th:transfer}
Let $d>0$ and $q\in\mathbb N$. If $\HH^2$ admits a proper $q$-coloring
at distance $d$, then it admits a measurable proper $q$-coloring at
the same distance.
\end{theorem}

\paragraph{A random coloring on a countable subgroup.}
Fix $d>0$ and put $c=\cosh d$. Let $F$ be the field of real numbers
algebraic over $\mathbb Q(c)$ and $A=F_{>0}$. The field $F$ is countable,
dense in $\R$ and closed under positive square roots. In the affine group
$\mathcal G$ of Section~\ref{sec:lower}, take the subgroup
$\Gamma=F\rtimes A$ with identity $e=(0,1)$.

Restrict a proper $q$-coloring to $\Gamma$. The space $\Omega$ of all
such colorings of $\Gamma$ is a nonempty closed subset of the compact
metrizable space $\{1,\ldots,q\}^{\Gamma}$. Left multiplication preserves
distances, so $\Gamma$ acts on $\Omega$ by $(g\omega)(u)=\omega(g^{-1}u)$.
As a discrete solvable group, $\Gamma$ is amenable. Hence $\Omega$
carries an invariant probability measure $\mathbb P$.

On $\Hh=L^2(\Omega,\mathbb P;\mathbb C)$ consider the unitary operators
\[
 \pi_g f(\omega)=f(g^{-1}\omega),\qquad
 N_x=\pi_{(x,1)},\qquad V_y=\pi_{(0,y)},\qquad V_yN_xV_y^{-1}=N_{yx}.
\]
For a fixed color, let $f$ indicate that color at $e$. Then $\pi_g f$
indicates the same color at $g$. By the half-plane distance formula,
$(-r,y)$ and $(0,z)$ are at distance $d$ precisely when
$r^2=2cyz-y^2-z^2$. Thus
\begin{equation}\label{eq:zero}
 \ip{N_{-r}V_y f}{V_z f}=0
 \qquad\text{if}\qquad r^2=2cyz-y^2-z^2,\quad y,z\in A,\quad r\in F.
\end{equation}

\paragraph{Continuous vectors.}
We use the usual real topologies on $F$ and $A$. The operators need
not depend continuously on $x$ or $y$. We will obtain continuous
vectors by averaging over small changes in the heights $y,z$ and
choosing $r$ to keep the distance equal to $d$.

\begin{lemma}\label{le:hull}
Let $W$ be a homomorphism from a metrizable group to the unitary
group of a Hilbert space.
A vector $v$ is \emph{continuous} if $\norm{W_gv-v}\to0$ as $g\to e$.
Let $P_W$ be the orthogonal projection onto the closed subspace of
continuous vectors. For every neighborhood $B$ of the identity,
\[
 P_Wv\in\co\{W_gv:g\in B\},
\]
where $\co$ denotes the closed convex hull.
\end{lemma}
\begin{proof}
The intersection of the indicated hulls over a decreasing neighborhood
basis is nonempty by weak compactness. Let $u$ be its unique point of
least norm. If $g_j\to e$, every weak cluster point of $W_{g_j}u$ belongs
to the intersection, since for each $B$ there is a neighborhood $B'$
with $g_j B'\subset B$ eventually. Such a cluster point has norm at most $\norm u$, hence is
$u$. Thus $W_{g_j}u\to u$ weakly and, by equality of norms, strongly.
Testing the shrinking hulls against any continuous vector $v'$ gives
$\ip{u}{v'}=\ip{v}{v'}$, proving the assertion.
\end{proof}

For each color indicator $f$ put
\[
                         p=P_N f,\qquad h=P_V p.
\]
Lemma~\ref{le:hull} shows that both projections preserve nonnegativity
and constants. Since $V_y$ preserves the closed subspace of
$N$-continuous vectors, so does $P_V$. Thus $h$ is continuous for both
actions. Our aim is to prove the orthogonality in \eqref{eq:zero}
for $h$.

\paragraph{The horizontal spectrum.}
Let $\K$ be the compact group of all characters of the discrete additive
group $F$, with Haar probability $m$. Its elements are homomorphisms
$\eta$ from $F$ to the unit circle. We take inner products linear in
the first variable. By the spectral theorem for abelian groups~\cite{Rudin},
there is a projection-valued measure $E$ on $\K$ such that
\[
 N_x=\int_{\K}\eta(x)\,dE(\eta),\qquad \mu_v(B)=\norm{E(B)v}^2,
\]
where $\mu_v$ denotes the spectral measure of $v$. Since
$V_y^{-1}N_x V_y=N_{x/y}$,
\[
 \mu_{V_yv}=(D_y)_*\mu_v,\qquad (D_y\eta)(x)=\eta(x/y).
\]
Each $D_y$ is a group automorphism of $\K$ preserving $m$.

The $N$-continuous vectors are precisely those whose spectral measures
are concentrated on
\[
 \C=\{x\mapsto e^{i\lambda x}:\lambda\in\R\}.
\]
This set is Borel, being a countable union of compact images.
One implication follows by dominated convergence. Conversely, for an
$N$-continuous vector $v$, the function $x\mapsto\ip{N_xv}{v}$ is
uniformly continuous on $F$ and extends to a continuous positive
definite function on $\R$. By Bochner's theorem it is the Fourier
transform of a finite measure on $\R$. Its image under
$\lambda\mapsto (x\mapsto e^{i\lambda x})$ equals $\mu_v$ by uniqueness
of Fourier transforms on $\K$. Also $m(\C)=0$. Indeed, along distinct
$x_j\in F$ tending to zero, $\int_\C\eta(x_j)\,dm(\eta)$ tends to
$m(\C)$ by dominated convergence and to zero by the Riemann--Lebesgue
lemma on $\K$.

Hence $p=E(\C)f$. Decompose $f-p$ according to the singular and absolutely
continuous parts of its spectral measure relative to $m$. Thus
\[
 f=p+b+a,\qquad \mu_b\perp m,\qquad \mu_b(\C)=0,\qquad \mu_a\ll m.
\]
The three summands are orthogonal. We will bound the average of $b$
uniformly in $z$ and that of $a$ for all but finitely many $z$.

\paragraph{The singular part.}
Suppose $b\ne0$, enumerate $A=\{s_j:j\ge1\}$ and put
\[
 \nu=\sum_{j\ge1}2^{-j}(D_{s_j})_*\mu_b,\qquad
 W_y v=\left(\frac{d(D_y)_*\nu}{d\nu}\right)^{1/2} v\circ D_y^{-1}
       \quad\text{on }L^2(\K,\nu).
\]
The measure $\nu$ is finite, singular to $m$ and gives zero mass to
$\C$. Each $(D_y)_*\nu$ has the same null sets as $\nu$, since $D_y$
permutes the measures in the sum. The chain rule makes $W$ a unitary
representation of $A$. It preserves nonnegative functions.

\begin{lemma}\label{le:sing}
The representation $W$ has no nonzero continuous vector. Moreover,
for $\psi=\sqrt{d\mu_b/d\nu}$, arbitrary $x_i\in F$, $y_i\in A$, and
nonnegative weights $\alpha_i$ in a finite sum,
\begin{equation}\label{eq:hell}
 \left\|\sum_i\alpha_i N_{x_i}V_{y_i}b\right\|
     \le \left\|\sum_i\alpha_i W_{y_i}\psi\right\|_{L^2(\nu)} .
\end{equation}
\end{lemma}
\begin{proof}
If $v$ is $W$-continuous, the measure $\sigma=|v|^2\nu$ satisfies
\[
 \norm{(D_y)_*\sigma-\sigma}_{\rm TV}
 =\big\||W_yv|^2-|v|^2\big\|_1
 \le 2\norm v\,\norm{W_yv-v}\longrightarrow0\quad(y\to1).
\]
Consequently $\phi(x)=\int\eta(x)\,d\sigma(\eta)$ is continuous at every
$x\ne0$ in $F$, since any nearby $x'$ has the form $x/y$ with $y$ near $1$.
On $L^2(\nu)$ the representation $M_u v(\eta)=\eta(u)v(\eta)$
has no nonzero continuous vector, since $\nu(\C)=0$. By
Lemma~\ref{le:hull}, zero is approximated by convex averages of $M_u v$
with $u$ arbitrarily close to zero. Pairing with $M_x v$ and using
$\ip{M_xv}{M_u v}=\phi(x-u)$ gives $\phi(x)=0$ for $x\ne0$.
Uniqueness of Fourier transforms forces $\sigma=\norm v^2m$,
so $\sigma\perp m$ implies $v=0$.

For \eqref{eq:hell}, set $u_i=N_{x_i}V_{y_i}b$. Its spectral density
relative to $\nu$ is $(W_{y_i}\psi)^2$, independent of $x_i$.
The matrix measure $(\ip{E(\cdot)u_i}{u_j})_{ij}$ is positive
semidefinite, so its Radon--Nikodym matrix is positive semidefinite
almost everywhere (test a countable dense set of vectors).
Its $ij$ entry is bounded in modulus by $(W_{y_i}\psi)(W_{y_j}\psi)$.
Integrating and expanding both squared norms proves \eqref{eq:hell}.
\end{proof}

\begin{proposition}[Averaging along the distance circle]\label{pr:circle}
For each color indicator $f$, the vector $h=P_VP_N f$ satisfies
\[
  \ip{N_{-r_0}h}{V_t h}=0
  \qquad(t\in A,\ r_0\in F,\ r_0^2=2ct-1-t^2>0).
\]
\end{proposition}
\begin{proof}
Fix $r_0,t$ as above. For $y$ near $1$ and $z$ near $t$ put
\[
 R(y,z)=\operatorname{sgn}(r_0)\sqrt{2cyz-y^2-z^2}.
\]
It takes values in $F$ for $y,z\in A$. Given $\epsilon>0$, choose
open intervals $Y,Z$ about $1,t$ in $A$ so that the radicand is
positive on the corresponding real rectangle and
\begin{equation}\label{eq:small}
 \norm{(N_{-R(y,z)}-N_{-r_0})V_y p}
 =\norm{(N_{(r_0-R(y,z))/y}-I)p}<\epsilon
 \qquad (y\in Y,\ z\in Z).
\end{equation}
Here we use only horizontal continuity of $p$.

\smallskip\noindent
\emph{First choose the heights $y_i$.}
On $\ell^2(A)$ let $\lambda_y\delta_s=\delta_{ys}$, where $\delta_s$
is the unit vector at $s$. Along distinct $y_j\to1$ all matrix
coefficients of $\lambda_{y_j}$ tend to zero, by approximation by
finitely supported vectors. Thus $\lambda$ has no nonzero continuous
vector for the real topology.
Apply Lemma~\ref{le:hull} to $V\oplus W\oplus\lambda$ and
$(p,\psi,\delta_1)$, omitting the middle component throughout if $b=0$.
By Lemma~\ref{le:sing} the projection is $(h,0,0)$. Thus there are
finitely many distinct $y_i\in Y$ and weights $\alpha_i\ge0$ summing
to one such that
\begin{equation}\label{eq:three}
 \left\|\sum_i\alpha_i V_{y_i}p-h\right\|<\epsilon,\qquad
 \left\|\sum_i\alpha_i W_{y_i}\psi\right\|<\epsilon,\qquad
 \sum_i\alpha_i^2<\epsilon^2.
\end{equation}
For $z\in Z$ define
\[
 B_v(z)=\sum_i\alpha_i N_{-R(y_i,z)}V_{y_i}v .
\]
By \eqref{eq:small}, \eqref{eq:three} and \eqref{eq:hell}, uniformly in $z$,
\[
 \norm{B_p(z)-N_{-r_0}h}<2\epsilon,\qquad \norm{B_b(z)}<\epsilon .
\]

\smallskip\noindent
\emph{The absolutely continuous part.}
In $\norm{B_a(z)}^2$ the diagonal contribution is at most
$\sum_i\alpha_i^2<\epsilon^2$, since $\norm a\le\norm f\le1$.
For $i\ne j$ the inner product is
\[
 \ip{N_{R(y_j,z)-R(y_i,z)}V_{y_i}a}{V_{y_j}a}.
\]
Both spectral measures are absolutely continuous with respect to $m$,
so their mixed measure is as well. Thus the inner product is a Fourier
coefficient of an $L^1(m)$ density at $R(y_j,z)-R(y_i,z)$.
By Riemann--Lebesgue on $\K$, its modulus is less than $\epsilon^2$
outside a finite subset of the \emph{discrete} group $F$.
Since
\[
 \frac{\partial^2 R}{\partial y\,\partial z}
           =\frac{(c^2-1)yz}{R(y,z)^3}
\]
has constant nonzero sign throughout the rectangle,
$z\mapsto R(y_j,z)-R(y_i,z)$ is strictly monotone. Each exceptional
translation rules out at most one $z$ for this pair. Taking the finite
union over pairs gives a finite set $S\subset Z$ such that
\[
                   \norm{B_a(z)}\le\sqrt2\,\epsilon\qquad(z\in Z\setminus S).
\]

\smallskip\noindent
\emph{Now vary the other height.}
Every term in $\ip{B_f(z)}{V_z f}$ vanishes by \eqref{eq:zero}.
Since $N_{-r_0}h$ is $N$-continuous and $V_z(f-p)$ is orthogonal
to the $N$-continuous subspace, we get
\[
 \big|\ip{N_{-r_0}h}{V_z p}\big|
 \le \norm{N_{-r_0}h-B_f(z)}\,\norm f
 \le (3+\sqrt2)\epsilon \qquad(z\in Z\setminus S).
\]
The closed convex hull of these $V_zp$ contains $V_t h$.
Indeed for $w\in Z\setminus S$ it contains $V_wh$ by
Lemma~\ref{le:hull} applied on a neighborhood of $1$ whose $w$-translate
lies in $Z\setminus S$. Let $w\to t$ and use continuity of $h$ under $V$.
The same bound thus holds with $V_t h$ in place of $V_zp$.
Letting $\epsilon\to0$ proves the proposition.
\end{proof}

\begin{proof}[Proof of Theorem~\ref{th:transfer}]
For the $q$ color indicators $f_i$ put $h_i=P_VP_N f_i$. Then
$h_i\ge0$ and $\sum_i h_i=1$. Each map $H_i(g)=\pi_g h_i$ on $\Gamma$
extends continuously to $\mathcal G$ with values in $\Hh$. Indeed,
$\pi_{(x,y)}=N_xV_y$ gives continuity at $e$, and
\[
 \norm{\pi_g h_i-\pi_{g'}h_i}=\norm{\pi_{g^{-1}g'}h_i-h_i}.
\]
Nonnegativity and the sum identity pass to the limit.

Write $\Sigma_d=\{s\in\mathcal G:\dist(e,s)=d\}$. For $s=(r,t)$ as in
Proposition~\ref{pr:circle},
\[
 \ip{h_i}{\pi_s h_i}=\ip{N_{-r}h_i}{V_t h_i}=0.
\]
Such $s$ are dense in $\Sigma_d$, since $t$ ranges over the dense subset
$A\cap(e^{-d},e^d)$ and both signs of the square root occur. The two
vertical points are obtained as limits. By unitarity and continuity,
\begin{equation}\label{eq:all}
 \ip{H_i(g)}{H_i(gs)}=0\qquad(g\in\mathcal G,\ s\in\Sigma_d).
\end{equation}

Choose jointly measurable representatives $H_i(g)(\omega)$. To do so,
take a countable dense list of nonnegative Borel functions in the positive
cone of $\Hh$. For each $n$ choose the first function within $2^{-n}$
of $H_i(g)$ in $\Hh$. This choice is Borel in $g$, and for each $g$ the
successive differences are summable in $L^1$. The pointwise limit, set
to zero where it fails to exist, represents $H_i(g)$.
Let $\kappa_\omega(g)$ be the first index $i$ with $H_i(g)(\omega)>0$,
defaulting to $1$. For each fixed $g,s$ in \eqref{eq:all}, the two labels
differ almost surely, since the coordinates sum to one and the products
of corresponding nonnegative coordinates vanish almost surely.

Apply Tonelli's theorem on $\Omega\times\mathcal G$ for each $s$ in
a countable dense subset of $\Sigma_d$. We obtain a single sample
$\kappa$ such that $\kappa(g)\ne\kappa(gs)$ for $\rho$-almost every $g$
for each such $s$. The same holds for every $s\in\Sigma_d$, with the
null set allowed to depend on $s$. Indeed,
for any compact box $K\subset\mathcal G$ and class $C_i=\{\kappa=i\}$,
\[
 s\longmapsto\int_K\ind_{C_i}(g)\ind_{C_i}(gs)\,d\rho(g)
\]
is continuous. Locally we may restrict the second indicator to a compact
set containing all the relevant $Ks$ and use strong continuity of right
translations on $L^2(\rho)$. The integral vanishes on a dense subset of
$\Sigma_d$, hence on all of $\Sigma_d$. Now exhaust $\mathcal G$ by
countably many such boxes.

We finish by a density point argument as in~\cite[Appendix~B]{Davies}.
Prescribe $\kappa(x)$ at each point $x$ of density one in its own color
class. These points form a conull set. On any finite vertex set $X$,
the assignment $x\mapsto\kappa(gx)$ is proper for almost every $g$.
Indeed, for each edge $xx'$ apply the preceding conclusion with
$s=x^{-1}x'$ and change variables by right translation.
For every prescribed $x\in X$, the proportion of $g$ in a ball about
$e$ with $\kappa(gx)=\kappa(x)$ tends to one as the radius tends to zero,
since $g\mapsto gx$ is a smooth diffeomorphism. Thus some $g$ satisfies
all the finite requirements at once. Compactness of
$\{1,\ldots,q\}^{\mathcal G}$ gives an everywhere proper extension.
It agrees with $\kappa$ off a null set and is therefore measurable for
completed hyperbolic area.
\end{proof}

Since $\chi(\HH^2;d)$ is finite for every $d>0$~\cite[\S2.4]{Kloeckner},
Theorem~\ref{th:transfer} gives $\chi_m(\HH^2;d)\le\chi(\HH^2;d)$.
The reverse inequality follows from the definition. Together with
Sections~\ref{sec:lower} and~\ref{sec:upper}, this proves Theorem~\ref{th:plane}.

\end{document}